\documentclass[11pt]{article}
\usepackage{graphicx}
\usepackage{amsmath,amsfonts,amsthm}
\usepackage{amssymb}
\usepackage{xcolor}
\usepackage{dsfont}
\usepackage{bbm}
\usepackage{bm}
\usepackage{enumitem}
\usepackage{hyperref}

\newcommand{\N}{\mathbb{N}}
\newcommand{\R}{\mathbb{R}}

\newcommand{\Z}{\mathbb{Z}}
\newcommand{\E}{\mathbb{E}}
\newcommand{\Prob}{\mathbb{P}}

\newtheorem{theorem}{Theorem}[section]
\newtheorem{lemma}{Lemma}[section]

\newtheorem{definition}{Definition}
\newtheorem{corollary}{Corollary}[section]
\newtheorem{proposition}{Proposition}[section]

\newtheorem{conjecture}{Conjecture}[section]

\usepackage[left=1in, right=1in, bottom = 1in, top = 1in]{geometry}
\title{Stochastic sandpile on $\Z$ mixes in linear time}
\author{Concetta Campailla, Robin Kaiser, Ecaterina Sava-Huss, Julia Überbacher}
\date{\today}

\begin{document}
\maketitle
\begin{abstract}
    We study the driven-dissipative stochastic sandpile on a finite interval of $\mathbb{Z}$ with sinks at both endpoints. We construct multiplicative eigenfunctions of its transition operator from signed harmonic functions and show that the corresponding eigenvalues have absolute value at most $3/5$, bound that is asymptotically sharp. To control the mixing time of the stochastic sandpile, we introduce an auxiliary reversible random walk on sign functions and couple it to the sandpile through the half-toppling representation. We show that, for every fixed $\varepsilon\in(0,1)$, the mixing time is linear in the interval length. More precisely, we prove that for every $\varepsilon\in (0,1)$
    \[
    \frac{1}{2}\leq\liminf_{m\to\infty}
  \frac{t_{\mathrm{mix}}^{(m)}(\varepsilon)}{m-1}\leq\limsup_{m\to\infty}
  \frac{t_{\mathrm{mix}}^{(m)}(\varepsilon)}{m-1}
  \leq \frac{4}{\varepsilon}+\frac{\log2}{2\log(5/3)}.
  \]
\end{abstract}

\section{Introduction}

Sandpile models were originally introduced by Bak, Tang and Wiesenfeld \cite{Bak-Tang-Wiesenfeld} as examples of self-organized criticality, a phenomenon in which a system subject to slow external driving and dissipation may exhibit critical behaviour without the fine-tuning of external parameters. In these models, particles are successively added to the vertices of a graph. Whenever the number of particles at a vertex exceeds a prescribed threshold, the vertex becomes unstable and may topple, redistributing particles to its neighbours. A single particle addition can thereby trigger a cascade of topplings, commonly referred to as an avalanche. Despite their simple local dynamics, sandpile models exhibit remarkably rich collective behaviour and have become an important subject of study in probability theory and statistical mechanics.

The classical abelian sandpile model (ASM), introduced by Bak, Tang and Wiesenfeld \cite{Bak-Tang-Wiesenfeld} and subsequently studied by Dhar~\cite{Dhar}, is distinguished by its deterministic toppling mechanism: whenever a vertex topples, it sends one particle along each incident edge. Dhar~\cite{Dhar} showed that these toppling operations satisfy an abelian property, meaning that the final stable configuration does not depend on the order in which unstable vertices are toppled. Together with the deterministic nature of the topplings, this property gives rise to a rich algebraic structure that has enabled a detailed analysis of the model, including its stationary distributions \cite{Dhar-automaton1990}, avalanche statistics \cite{Jarai-Zd, 2026-stab-z2-ahmed, 2026-stabilisation-comb}, infinite-volume limits \cite{Infinitevolumelimit}, and spectral and mixing properties \cite{JerisonLevinePike2019}. 

An important variation is the stochastic sandpile model (SSM), introduced by Manna \cite{Manna}, in which particles are redistributed randomly during topplings. In the stochastic sandpile model, a vertex becomes unstable as soon as it contains at least two particles, and each toppling sends two particles independently to randomly chosen neighbours. Thus, in contrast to the classical abelian sandpile, randomness enters not only through the addition of particles but also through their redistribution. Although the stochastic sandpile retains an abelian property when formulated using suitable instruction stacks, the randomness of the topplings makes many of the algebraic techniques developed for the classical model difficult to apply directly. This raises the natural question of which properties of the classical abelian sandpile extend to its stochastic counterpart, and which new methods are needed to understand its dynamics.

The stochastic sandpile model exhibits more robust universality properties than the classical abelian sandpile, as suggested by the density conjecture and the hockey stick conjecture, which are expected to hold for the stochastic sandpile model but fail for the abelian sandpile model \cite{Fey-Levine-Wilson-1,Fey-Levine-Wilson-2, Jo-Jeong-2010}. This has motivated growing interest in the mathematical study of the SSM. Two versions of the model have been studied: the fixed-energy version, in which the total number of particles is conserved, and the driven-dissipative version, in which particles are added at each step and may leave the system during stabilization. The fixed-energy SSM takes place on infinite  vertex-transitive graphs, where initially the number of particles at each vertex is an independent Poisson random variable of parameter $\rho>0$. The model exhibits an absorbing-state phase transition as the initial particle density varies. More precisely, there exists a critical density $\rho_\text{fix}$ such that if $\rho<\rho_{\text{fix}}$, every vertex is visited only finitely many times almost surely, and if $\rho>\rho_{\text{fix}}$, every vertex is visited infinitely many times almost surely \cite{rolla-sidoravicius-ARW-SSM-2012}. It was proved that the critical density $\rho_\text{fix}$ of the model on $\Z^d$ is strictly between zero and one for any $d\geq 1$ \cite{Campailla-Forien-Taggi, Hoffman-Hu-Richey-Rizzolo, Podder-Rolla}. For the driven-dissipative SSM, a procedure was developed to exactly sample from the stationary distribution of the model in all connected finite graphs. Moreover, the stationary density of the model on the complete graph tends to $1/2$ as the number of vertices tends to infinity \cite{campailla2026stochasticsandpilemodelexact}.
The density conjecture states that the critical density of the fixed-energy model coincides with the stationary density of the driven-dissipative model, see for example \cite{Dickman-Muñoz-Vespignani-Zapperi, Levine-Silvestri} and Section \ref{sec:conclusion} for a presentation.
\subsection{Main results}

The aim of the underlying paper is to study spectral properties and the mixing behaviour of the driven-dissipative stochastic sandpile on finite intervals of \(\mathbb Z\). More precisely, we consider the interval \(I_m=\{1,\ldots,m-1\}\), with absorbing boundary vertices at \(0\) and \(m\) and denote by \(\eta\in\mathbb{N}^{I_m}\) a particle configuration, where \(\eta(x)\) represents the number of particles at vertex \(x\). The driven-dissipative dynamics forms a Markov chain on the space \(\Sigma_m=\{0,1\}^{I_m}\) of stable configurations. At each time step, a vertex is chosen uniformly at random from \(\{0,\ldots,m\}\) and a particle is added at that vertex to the current configuration. The resulting configuration is then stabilized using the stochastic toppling rules, with particles being immediately removed when they reach the boundary. We denote the transition operator of this Markov chain by \(P_m\).

For the classical abelian sandpile, the spectral properties of the driven-dissipative Markov chain can be studied using multiplicative harmonic functions, as demonstrated in \cite{JerisonLevinePike2019}. These functions are invariant under individual topplings and consequently give rise to eigenfunctions of the transition operator. In the stochastic sandpile, random redistribution of particles prevents us from applying the same approach, since a multiplicative function need not be preserved under every realization of a toppling. Nevertheless, we may weaken this requirement and instead look for multiplicative functions whose expectation is preserved under topplings.
To this end, consider a function \(h:\{0,\ldots,m\}\to\mathbb R\) satisfying \(h(0)=h(m)=1\) and associate with it the multiplicative observable
\[
f_h(\eta)=\prod_{x\in I_m}h(x)^{\eta(x)}, \qquad \eta\in \N^{I_m}.
\]
When a vertex \(x\) with $\eta(x)\geq 2$ topples, two particles are removed from \(x\) and independently sent to \(x-1\) or \(x+1\), each with probability \(1/2\). Thus, the factor \(h(x)^2\) associated with the two removed particles is replaced, in expectation, by
\(\big(\frac{h(x-1)+h(x+1)}{2}\big)^2\).
Consequently, the expectation of \(f_h\) is preserved under topplings whenever $h(x)^2=\big(\frac{h(x-1)+h(x+1)}{2}\big)^2$ for all $x\in I_m$.
Equivalently, there exists a sign function \(\delta:I_m\to\{-1,1\}\) such that
\[
h(x)=\delta(x)\frac{h(x-1)+h(x+1)}{2},\qquad x\in I_m.
\]
We call such a pair \((\delta,h)\) a signed harmonic pair. The corresponding multiplicative functions $f_h$ give rise to martingales during stabilization and, in turn, to eigenfunctions of the driven-dissipative transition operator. This allows us to extend the multiplicative harmonic function approach from \cite{JerisonLevinePike2019} to the stochastic setting. On finite intervals, we obtain explicit eigenfunctions and asymptotically sharp bounds on the corresponding nontrivial eigenvalues, as summarized in this theorem.

\begin{theorem}[Spectral properties of the driven-dissipative chain on $\Z$]\label{thm:main1}
    Let $m\geq 2$, and write $I_m=\{1,\ldots,m-1\}$ and $\Sigma_m=\{0,1\}^{I_m}$. For every sign function $\delta:I_m\to\{-1,1\}$, there exists a unique function $h_\delta:\{0,\ldots,m\}\to\mathbb{R}$ satisfying
\[
 h_\delta(0)=h_\delta(m)=1, \qquad
 \forall x\in I_m:h_\delta(x)=\delta(x)\frac{h_\delta(x-1)+h_\delta(x+1)}{2}.
\]
Define $f_\delta:\N^{I_m}\to \R$ and $\lambda_\delta$ by
\[
 f_\delta(\eta)=\prod_{x\in I_m} h_\delta(x)^{\eta(x)},
 \qquad
 \lambda_\delta=\frac{1}{m+1}\sum_{x=0}^{m}h_\delta(x).
\]
Then the following assertions hold:
\begin{enumerate}
\item[(i)] \textbf{Eigenfunctions.} The function $f_\delta$ is an  eigenfunction of the transition operator $P_m$ with eigenvalue  $\lambda_\delta$, that is $P_m f_\delta=\lambda_\delta f_\delta.$
\item[(ii)] \textbf{Spectral bounds.} If $\delta\not\equiv 1$, then
 $ -\frac13<\lambda_\delta\leq\frac35$.
 In particular, $|\lambda_\delta|\leq 3/5$, and this bound is asymptotically sharp in the sense that $\lim_{m\to\infty}\max_{\delta\not\equiv 1}\lambda_\delta=\frac35$.
\item[(iii)] \textbf{Completeness.} If $4\nmid m$, then the family of functions
$ \mathcal{F}_m:=\{f_\delta:\delta\in\{-1,1\}^{I_m}\} $
 is a basis of $\mathbb{R}^{\Sigma_m}$. Consequently, $P_m$ is diagonalizable and its eigenvalues, counted with algebraic multiplicity, are precisely the numbers $\lambda_\delta$. If $4\mid m$, this family does not span $\mathbb{R}^{\Sigma_m}$.
\end{enumerate}
\end{theorem}
An interesting feature of Theorem \ref{thm:main1} is the dependence of the completeness of the multiplicative eigenfunctions on the length of the interval. When \(4\mid m\), distinct sign functions may yield the same signed harmonic function, so that the corresponding multiplicative eigenfunctions fail to span the space of functions on stable configurations. Nevertheless, the eigenfunction construction and the uniform eigenvalue bound remain valid for all interval lengths.
Although Theorem \ref{thm:main1} provides explicit spectral information on the stochastic sandpile, it does not yield estimates on the rate of convergence to stationarity. In contrast to the classical abelian sandpile, the transition operator of the stochastic sandpile is generally not normal and its multiplicative eigenfunctions need not be orthogonal. To overcome this, we exploit a connection between the stochastic sandpile and an auxiliary reversible Markov chain on the space of sign configurations $\{-1,1\}^{I_m}$. This connection is based on the half-toppling representation, in which particles are moved individually and the parity of the number of half-topplings at each vertex is recorded. The auxiliary chain evolves by flipping the signs at vertices visited an odd number of times by a simple random walk killed upon reaching the boundary. It is a reversible random walk on a finite abelian group, and its eigenfunctions form an orthonormal basis consisting of group characters. Remarkably, the corresponding eigenvalues are precisely the quantities $\lambda_\delta$ obtained from the signed harmonic functions in Theorem \ref{thm:main1}. Thus, our spectral estimates can be applied directly to this auxiliary chain.

The connection with the original sandpile dynamics is established through Proposition \ref{prop:operators-commute}, which follows the exact-sampling argument of \cite{campailla2026stochasticsandpilemodelexact} and yields a coupling between the two Markov chains. This allows us to transfer mixing estimates from the auxiliary chain to the stochastic sandpile started from the fully occupied configuration. To handle arbitrary initial configurations, we show that the worst-case scenario for mixing is always achieved when starting in the empty configuration. From then on, we only need to investigate how long it takes to fully saturate the whole interval, when starting empty and adding particles, which stabilize via half-topplings.

Let $\pi_m$ denote the unique stationary distribution of the driven-dissipative stochastic sandpile on~$I_m$. For $t\in\mathbb{N}$, define the worst-case total variation distance by
\[
  d_m(t):=\max_{\eta\in\Sigma_m}
  \left\|P_m^t(\eta,\cdot)-\pi_m\right\|_{\mathrm{TV}},
\]
and for $\varepsilon\in(0,1)$, the mixing time is defined as
\[
  t_{\mathrm{mix}}^{(m)}(\varepsilon)
  :=\min\bigl\{t\in\mathbb{N}:d_m(t)\leq\varepsilon\bigr\}.
\]
We prove the following bounds on the mixing times for the driven-dissipative stochastic sandpile on $\Z$.
\begin{theorem}[Linear mixing of the stochastic sandpile Markov chain on $\Z$]\label{thm:main2}
For every $\varepsilon\in(0,1)$, we have
\[
  \frac{1}{2}\leq\liminf_{m\to\infty} \frac{t_{\mathrm{mix}}^{(m)}(\varepsilon)}{m-1}\leq\limsup_{m\to\infty} \frac{t_{\mathrm{mix}}^{(m)}(\varepsilon)}{m-1} \leq \frac{4}{\varepsilon}+\frac{\log2}{2\log(5/3)}.
\]
In particular, $t_{\mathrm{mix}}^{(m)}(\varepsilon)=\Theta_\varepsilon(m)$.
\end{theorem}

\section{Preliminaries}\label{sec:prelim}

\textbf{Stochastic sandpiles.} Consider a finite, connected graph $G=(V \cup \{s\},\,E)$ where the distinguished vertex $s$ is the sink vertex. A particle configuration on $G$ is a function $\eta: V \to \N$ that assigns to each vertex the number of particles staying on this vertex. Particles on the sink vertex leave the system forever. We classify a vertex $v \in V$ as stable if $\eta(v)\leq 1$ and unstable otherwise. We say that a particle configuration is stable if all the vertices are stable; otherwise we call the configuration unstable. An unstable site topples at rate 1. The toppling of an unstable vertex $v$ is defined by removing 2 particles from this vertex, and redistributing them to neighbouring vertices that are chosen independently and uniformly, meaning that both the particles perform an independent simple random walk step. 

\textbf{Diaconis-Fulton representation.}
To describe the stabilization of an unstable configuration, we employ the Diaconis-Fulton representation \cite{rolla-sidoravicius-ARW-SSM-2012}. For every $v \in V$ and every neighbour~$y$ of $v$, denoted by $y\sim v$, define the operator $J_{vy}$ corresponding to a particle jumping from $v$ to $y$ by
\[J_{vy}\eta(z)= 
\begin{cases}
    \eta(v)-1 &\text{if } z = v,\\
    \eta(y)+1 &\text{if } z = y \neq s,\\
    \eta(z) & \text{otherwise,}
\end{cases}\]
for any $\eta\in \N^V$ such that $\eta(v)\geq 1$. To each site~$v \in V$ we assign an array of instructions~$(\xi_{v,i})_{i \in \N}$ where each element of the array takes as value an element of $\{J_{vy}: y \sim v\}$ independently with probability $1/\deg_G(v)$, where $\deg_G(v)$ denotes the degree of vertex $v$ in the graph $G$. Fix a realization of $(\xi_{v,i})_{v \in V, i \in \N}$ and consider an unstable configuration~$\eta:V \to \N$ and the odometer function $H:V \to \N$ that indicates how many instructions have been used so far at each site. For any $v\in V$ unstable in $\eta$ (i.e., $\eta(v)\geq 2$) the toppling operator $T_v$ is defined as
\[
T_v(\eta,H)=(\xi_{v,H(v)+1} \xi_{v,H(v)} \eta, H(v)+2\cdot \mathbbm{1}_v)
\]
where $\mathbbm{1}_{v}(z)=1$ if $v=z$ and $0$ otherwise. We say that the toppling operation $T_v$ is legal for $(\eta,H)$ if $x$ is unstable in $\eta$, and illegal otherwise. We let $H = 0$ indicate $H(v) = 0$ for all $v\in V$, and we abbreviate $T_v(\eta,0)$ as $T_v\eta$. 

\textbf{Half-topplings.}
We now introduce the \textit{half-toppling} operation, which moves the particles one at a time instead of in pairs. To ensure that this formulation is equivalent to the toppling dynamics described above, we must keep track of the number of half-topplings performed at each site and we allow a half-toppling at a site containing a single particle when this number is odd. 

Fix an array of instructions $\xi =(\xi_{v,i}\,:\, v \in V,\, i \in \N)$, a particle configuration~$\eta \in \N^V$ and an odometer vector $H\in \N^V$. A site $x$ is unstable in $(\eta,H)$ if $\eta(x) \geq 2$ or $\eta(x) = 1$ and $H(x)$ is odd, otherwise we say that the vertex is stable. The pair $(\eta,H)$ is stable in $V$ if every site of $V$ is stable, otherwise we say that $(\eta,H)$ is unstable in $V$. 
If~$\eta(v)\geq 1$, we say we half-topple~$v$ when we act on~$(\eta, H)$ through the operator~$\mathcal{T}_v$, which is defined as
\[
\mathcal{T}_v(\eta,H)=(\xi_{v,H(v)}\eta,H(v)+\mathbbm{1}_v).
\]
The half-toppling operation~$\mathcal{T}_v$ at~$v$ is called legal for~$(\eta, H)$ when~$v$ is unstable in~$(\eta, H)$. Given a sequence~$\alpha = (v_1,\,v_2,\,\dots,\,v_k)$ of non-sink sites, we denote by~$\mathcal{T}_\alpha = \mathcal{T}_{v_k} \mathcal{T}_{v_{k-1}}\cdots \mathcal{T}_{v_2} \mathcal{T}_{v_1}$ the composition of the half-topplings at the sites~$v_1,\, v_2,\dots,\,v_{k-1},\, v_k$, in that order. We call~$\mathcal{T}_\alpha$ legal for~$(\eta, H)$ if~$\mathcal{T}_{v_1}$ is legal for~$(\eta, H)$ and~$\mathcal{T}_{v_\ell}$ is legal for~$\mathcal{T}_{(v_1,\,v_2,\,\dots,\,v_{\ell-1})}(\eta, H)$ for each~$\ell = 2,\,\dots,\,k$. In this case we call~$\alpha$ a legal sequence of half-topplings for~$(\eta, H)$. We say that~$\alpha$ stabilizes~$(\eta, H)$ if every site~$v \in V$ is stable in~$\mathcal{T}_{\alpha}(\eta,H)$. Let~$m_\alpha=\sum_{\ell=1}^k \mathbbm{1}_{v_\ell}$, so that $m_\alpha(v)$ counts the number of times the site $v$ appears in the sequence~$\alpha$. The following lemma gives one of the fundamental properties of the Diaconis-Fulton representation. For the proof, we refer to~\cite{rolla-sidoravicius-ARW-SSM-2012}.

 \begin{lemma}[Abelian property]\label{abelianproperty}
 If~$\alpha$ and~$\beta$ are both legal sequences of half-topplings for~$(\eta,H)$ that stabilize~$(\eta,H)$, then~$m_{\alpha}=m_{\beta}$ and~$\mathcal{T}_{\alpha}(\eta, H)=\mathcal{T}_{\beta}(\eta,H)$.
\end{lemma}

The abelian property ensures that the number of instructions used and the final configuration obtained stabilizing \((\eta,H)\) do not depend on the choice of the legal half-toppling sequence. We can therefore define the resulting stable configuration without specifying the order in which the half-topplings are performed.
On a pair configuration~$(\eta, 0)$, the composition of two consecutive half-topplings at the same site corresponds to a full toppling, which moves two particles according to two consecutive instructions. Therefore the toppling operator $T_v$ can be viewed as the composition of two consecutive half-topplings at $v$, namely $T_v= \mathcal{T}_v \circ \mathcal{T}_v$.
In particular, the abelian property also holds for topplings.

\textbf{Driven-dissipative Markov chain.}
 For any $\eta\in\N^V$ and $v\in V$, we write $(\eta+\mathbbm{1}_v)^\circ$ for the stable configuration obtained by adding to $\eta$ one particle at $v$ and then performing legal topplings (or, equivalently, legal half-topplings) until the configuration becomes stable, with particles being instantaneously removed whenever they jump to the sink. By the abelian property, the resulting configuration does not depend on the choice of the legal toppling sequence. 
 
 The driven-dissipative Markov chain on the set $\{0,1\}^V$ of all stable configurations is defined as follows.  Given the stable configuration $\eta_n$, choose a site $X_{n+1}$ uniformly from $V\cup \{s\}$. If $X_{n+1}$ is the sink, then we set $\eta_{n+1}=\eta_n$.  If $X_{n+1}\in V$, we set $\eta_{n+1}=(\eta_n+\mathbbm{1}_{X_{n+1}})^\circ$. The process $(\eta_n)_{n\geq 0}$ is an irreducible and aperiodic Markov chain with a unique stationary distribution.
It is worth noting that, instead of choosing a vertex uniformly at random, one can choose it according to an arbitrary probability distribution on $V\cup\{s\}$ which is not supported on $\{s\}$. This gives a different Markov chain with the same stationary distribution, as shown in \cite{campailla2026stochasticsandpilemodelexact}.

\section{Spectral description of the driven-dissipative chain}

In this section we analyze the eigenvalues and eigenfunctions of the driven-dissipative Markov chain, and prove Theorem \ref{thm:main1}. As shortly discussed in the introduction, the idea relies on signed harmonic pairs, which can be used to define the eigenfunctions multiplicatively. Despite our theorem being stated for subgraphs of $\Z$, the construction via signed harmonic pairs works on any finite graph with a sink. So we introduce the eigenfunction construction for arbitrary graphs.

For now, let $G=(V\cup\{s\},\,E)$ be a finite, connected graph with sink vertex $s$. Let $\eta_0\in\{0,1\}^V$ be any stable particle configuration and let $(\eta_n)_{n\in\N}$ be the driven-dissipative Markov chain on $G$ starting from $\eta_0$. Our construction is motivated by the deterministic case of abelian sandpiles \cite{JerisonLevinePike2019}, where the construction of eigenfunctions relies on identifying invariants under the toppling operations. Since in the stochastic sandpile model, topplings are random outcomes themselves, demanding invariance under all possible topplings is a too strong restriction. We consider instead observables that are invariant in expectation and carry out our construction from this viewpoint.
Assume that we are given a sandpile observable in multiplicative form
$$f_h(\eta)=\prod_{v\in V}h(v)^{\eta(v)}, \qquad \eta\in \N^{V}$$
that is invariant in expectation under all topplings. If we topple the particle configuration $\eta$ at vertex $v\in V$, then since a toppling sends out two particles independently of each other, in expectation we obtain
$$\mathbb{E}[f_h(T_v\eta)]=f_h(\eta)h(v)^{-2}\Big(\frac{1}{\deg_G(v)}\sum_{w\sim v}h(w)\Big)^2.$$
In the expression above, the factor $h(v)^{-2}$ describes the loss of two particles at $v$ when toppling at vertex $v$, and the factor $\Big(\frac{1}{\deg_G(v)}\sum_{w\sim v}h(w)\Big)^2$ describes the independent movement of the two particles sent out from $v$. Thus, if we want the function $f_h$ to be invariant in expectation under all toppling operations, we must require that for all $v\in V$
$$h(v)^2=\Big(\frac{1}{\deg_G(v)}\sum_{w\sim v}h(w)\Big)^2\qquad\text{and}\qquad h(s)=1.$$
Remark that asking for equality of the squared expressions is equivalent to demanding that the non-squared terms are equal up to the choice of the sign, and this motivates the following definition.
\begin{definition}[Signed harmonic pairs]
    Let $G=(V\cup\{s\},E)$ be a finite graph with sink vertex $s$, and let $\delta:V\to\{-1,1\}$ be a sign function that assigns to every non-sink vertex either a positive or a negative sign. Let also $h:V\cup\{s\}\to\R$ be a solution to the equation
    \begin{equation}\label{signed-harmonic-property}
        \forall v\in V:h(v)=\frac{\delta(v)}{\deg_G(v)}\sum_{w\sim v}h(w)\qquad\text{and}\qquad h(s)=1.
    \end{equation}
    We call the pair $(\delta,h)$ a signed harmonic pair.
\end{definition}
The following is an easy observation.
\begin{lemma}\label{lem:uniqueness}
    Let $\delta:V\to\{-1,1\}$ be a sign configuration on $G$. Then there exists a unique function $h:V\cup\{s\}\to\R$ such that $(\delta,h)$ is a signed harmonic pair.
\end{lemma}
\begin{proof}
    We give an explicit construction of $h$ using a simple random walk on $G$ stopped at the sink~$s$. Let $(Y_n)_{n\in\N}$ be a simple random walk on $G$, and denote by $\tau_s$ the first-visit time of the sink $s$. Since $G$ is connected, $\tau_s<\infty$ almost surely.
    For a sign configuration $\delta$, define $h(v)=\mathbb{E}_v\Big[\prod_{i=0}^{\tau_s-1}\delta(Y_i)\Big]$ for any $v\in V$ and set $h(s)=1$. Conditioning on the first step of the walk, for any $v \in V$ we obtain
    \begin{align*}
        h(v)=\mathbb{E}_v\bigg[\prod_{i=0}^{\tau_s-1}\delta(Y_i)\bigg]=\delta(v)\sum_{w\sim v}\frac{1}{\deg_G(v)}\mathbb{E}_v\bigg[\prod_{i=1}^{\tau_s-1}\delta(Y_i)\Big\vert Y_1=w\bigg]=\frac{\delta(v)}{\deg_G(v)}\sum_{w\sim v}h(w).
    \end{align*}
    Thus $(\delta,h)$ is a signed harmonic pair. For uniqueness take $g$ is such that $(\delta,g)$ is a signed harmonic pair. Iterating the signed harmonic equation over the random walk trajectory, we get
    $$g(v)=\mathbb{E}_v\bigg[\prod_{i=0}^{\min\{\tau_s,n\}-1}\delta(Y_i)g(Y_{\min\{\tau_s,n\}})\bigg],$$
    for any $v\in V$ and $n\in\N$. Letting $n$ go to infinity, and using bounded convergence, we obtain
    $$g(v)=\lim_{n\to\infty}\mathbb{E}_v\bigg[\prod_{i=0}^{\min\{\tau_s,n\}-1}\delta(Y_i)g(Y_{\min\{\tau_s,n\}})\bigg]=\mathbb{E}_v\left[\prod_{i=0}^{\tau_s-1}\delta(Y_i)\right]=h(v),$$
    for any $v \in V$. The definition of a signed harmonic pair gives $g(s)=1=h(s)$, so  $g=h$, and this proves uniqueness.
\end{proof}
The following result follows from the proof of Lemma \ref{lem:uniqueness}.

\begin{corollary}\label{cor:bound}
    Let $(\delta,h)$ be a signed harmonic pair. Then for all $v\in V\cup\{s\}$ it holds $|h(v)|\leq 1$.
\end{corollary}

\subsection{Eigenfunctions and toppling invariants in mean}

We use in this section signed harmonic pairs to construct eigenfunctions of the driven-dissipative Markov chain as multiplicative observables.

\begin{definition}[Multiplicative observables]\label{def-multiplicative observables}
    Let $G=(V\cup\{s\},E)$ be a finite, connected graph. Consider a signed harmonic pair $(\delta,h)$ on $G$. A multiplicative (sandpile) observable is a function $f_\delta:\N^V\to\R$ defined as
    $$f_\delta(\eta)=\prod_{v\in V}h(v)^{\eta(v)}.$$
\end{definition}
The signed harmonic property of the pair $(\delta,h)$ forces the multiplicative observable to be invariant in expectation under all topplings. We can use this invariance under single topplings and extend it to an invariance under stabilization, by modeling the stabilization process under the multiplicative observable as a martingale.

\begin{lemma}\label{lem:toppling-invariance}
    Let $(\delta,h)$ be a signed harmonic pair with corresponding multiplicative observable $f_\delta$, and assume that $h(v)\neq 0$ for any $v\in V$. Then for any $v\in V$ and any particle configuration $\eta \in \N^V$ it holds 
    $\mathbb{E}[f_\delta(T_v\eta)]=f_\delta(\eta)$.
\end{lemma}
\begin{proof}
    The claim follows immediately from
    $$\mathbb{E}[f_\delta(T_v\eta)]=f_\delta(\eta)h(v)^{-2}\Big(\frac{1}{\deg_G(v)}\sum_{w\sim v}h(w)\Big)^2,$$
    together with the signed harmonic property \eqref{signed-harmonic-property} of $(\delta,h).$
\end{proof}

We show next that the multiplicative observables are also invariant in expectation under the whole stabilization procedure. If we know the stabilizing sequence of toppled vertices $v_1,...,v_n$, and if we also know that a given vertex $v\in V$ appears in this sequence, then knowing that $v$ must topple at least once influences the topplings that occur before toppling $v$, since eventually $v$ must receive enough particles to become unstable. So we cannot just use the independence of the toppling operations.
Instead, we will use the martingale property of the stabilization process under the multiplicative observable, together with optional stopping. 
For any $\eta \in \N^V$, denote by $\eta^\circ$ the stable configuration obtained by stabilizing $\eta$ through legal topplings (well defined by the abelian property, see Section \ref{sec:prelim}).
\begin{proposition}\label{prop:stabilization-invariance}
    Let $G=(V\cup \{s\}, E)$ be a finite, connected graph with a sink vertex $s$. Let $(\delta,h)$ be a signed harmonic pair and let $f_\delta$ be its multiplicative observable. Then for any particle configuration $\eta \in \N^V$ it holds 
    $\mathbb{E}[f_\delta(\eta^\circ)]=f_\delta(\eta)$.
\end{proposition}
\begin{proof}
    Let $\eta \in \N^V$ be a particle configuration. If $\eta$ is already stable, then there is nothing to prove, so we assume that $\eta$ is unstable. We model the stabilization as a sequence of configurations $(\eta_n)_{n\in\N}$, and set $\eta_0=\eta$. For each $n\geq 1$, if $\eta_{n-1}$ is stable, set $\eta_n=\eta_{n-1}$. Otherwise, if $\eta_{n-1}$ is unstable, pick a vertex $v\in V$ with $\eta_{n-1}(v)\geq 2$ and set $\eta_n=T_v\eta_{n-1}$. Denote by $\tau:=\inf\{n\geq 0:\eta_n\in \{0,1\}^V\}$ the first time the sequence $(\eta_n)_{n\in\N}$ is stable, and notice that $\tau$ is finite almost surely because $G$ is finite.  
    By Lemma \ref{lem:toppling-invariance}, it  holds 
    $$\mathbb{E}[f_\delta(\eta_{n+1})\vert\eta_n]=f_\delta(\eta_n),$$
    and thus the sequence $(f_\delta(\eta_n))_{n\in\N}$ is a martingale. Since $h$ is bounded, so is $f_\delta$, therefore $(f_\delta(\eta_n))_{n\in\N}$ is a bounded martingale. Thus, by the optional stopping theorem we obtain
    $$\mathbb{E}[f_\delta(\eta^\circ)]=\mathbb{E}[f_\delta(\eta_\tau)]=f_\delta(\eta_0)=f_\delta(\eta),$$
    concluding the proof.
\end{proof}

The first part of Theorem \ref{thm:main1} is now a simple consequence of Proposition \ref{prop:stabilization-invariance}.

\begin{proof}[Proof of Theorem \ref{thm:main1}~(i)]
    Let $(\delta,h)$ be a signed harmonic pair on the interval $I_m$, and let $f_\delta$ be a multiplicative observable. It holds 
    $$P_m f_\delta(\eta)=\frac{1}{m+1}\sum_{x=0}^m\mathbb{E}[f_\delta((\eta+\mathbbm{1}_x)^\circ)]=\frac{f_\delta(\eta)}{m+1}\sum_{x=0}^m h(x),$$
    where in the second equality we have used the invariance under stabilization in Proposition \ref{prop:stabilization-invariance}.
\end{proof}

\subsection{Bound on the eigenvalues on the line}

Using signed harmonic pairs, we have previously described the eigenfunctions of the driven-dissipative Markov chain via multiplicative observables. In this section, we use this description in order to characterize the eigenvalues of the driven-dissipative chain on finite subsets of $\Z$. 

For the rest of the paper, the underlying graphs are finite line segments $I_m=\{1,\dots,m-1\}$ with vertices $0$ and $m$ identified as sinks.
For a signed harmonic pair $(\delta,h)$, define  $u_\delta:\{0,...,m\}\to\R$ by $u_\delta(x)=\frac{1-h(x)}{2}.$ Then, for any $x \in I_m$ it holds
\begin{equation}\label{signed-harmonic-eq}
    \Delta u_\delta(x)=u_\delta(x+1)+u_\delta(x-1)-2u_\delta(x)=\begin{cases}
    0,&\delta(x)=1,\\
    2-4u_\delta(x),&\delta(x)=-1,
\end{cases}
\end{equation}
thus $u_\delta$ is affine between consecutive minus sites, i.e., sites $x \in I_m$ with $\delta(x)=-1$. This piecewise affine function plays an important role in the uniform bounds on the eigenvalues of the driven-dissipative chain. Recall the definition of the eigenvalue associated to $(\delta,h)$
$$\lambda_\delta=\frac{1}{m+1}\sum_{x=0}^m h(x).$$
\begin{proposition}\label{prop:eigenvalue-bound}
Let $(\delta,h)$ be a signed harmonic pair with $\delta\not\equiv 1$. Then it holds 
$-\frac{1}{3}\leq\lambda_\delta\leq\frac{3}{5}.$
\end{proposition}
\begin{proof}
    Let $0<n_1<\cdots<n_k<m$ be the minus sites and put $n_0=0$, $n_{k+1}=m$, and $a_i=n_{i+1}-n_i$, so $a_i$ represents the distance between two consecutive minus sites. It holds $u_\delta(n_0)=u_\delta(n_{k+1})=0$ and $\sum_{i=0}^k a_i=m$. Moreover, since $u_\delta$ is affine between consecutive minus sites, its sum between minus sites $n_i$ and $n_{i+1}$ is uniquely determined by its value at $n_i$ and $n_{i+1}$. We obtain
\begin{equation}\label{eq:udelta}
\begin{aligned}
    U(\delta):=\sum_{x=0}^m u_\delta(x) &= \frac{1}{2}u_\delta(n_0) + \frac{1}{2}\sum_{i=0}^k a_i (u_\delta(n_i)+u_\delta(n_{i+1})) + \frac{1}{2}u_\delta(n_{k+1})
        \\&= \frac{1}{2}\sum_{i=0}^k a_i (u_\delta(n_i)+u_\delta(n_{i+1})).
\end{aligned}
\end{equation}
We prove the lower and the upper bound on the eigenvalues $\lambda_{\delta}$ separately.

\textbf{Lower bound.} For the lower bound, we prove that $U(\delta)\leq \frac{2m}{3}$, and for doing so, we show that for all $i\in\{0,...,k\}$ it holds $u_\delta(n_i)+u_\delta(n_{i+1})\leq \frac{4}{3}$. 
By Corollary \ref{cor:bound}, we have $u_\delta\geq 0$, and applying \eqref{signed-harmonic-eq} at site $n_i$ gives
$$u_\delta(n_i+1)+u_\delta(n_i-1)-2u_\delta(n_i)=2-4u_\delta(n_i),$$
which implies $u_\delta(n_i+1)\leq 2-2u_\delta(n_i)$. Similarly, we obtain $u_\delta(n_{i+1}-1)\leq 2-2u_\delta(n_{i+1})$. Adding these two inequalities yields
$$u_\delta(n_i+1)+u_\delta(n_{i+1}-1)\leq 4-2(u_\delta(n_{i})+u_\delta(n_{i+1})).$$
Since $u_\delta$ is affine between two consecutive minus sites, it holds
$$u_\delta(n_i+1)=\Big(1-\frac{1}{a_i}\Big)u_\delta(n_i)+\frac{1}{a_i}u_\delta(n_{i+1}),\qquad u_\delta(n_{i+1}-1)=\frac{1}{a_i}u_\delta(n_i)+\Big(1-\frac{1}{a_i}\Big)u_\delta(n_{i+1}),$$
and adding these two identities yields
$$u_\delta(n_i+1)+u_\delta(n_{i+1}-1)=u_\delta(n_i)+u_\delta(n_{i+1}).$$
Combining this with our previous inequality, we obtain
$$u_\delta(n_i)+u_\delta(n_{i+1})\leq 4-2(u_\delta(n_i)+u_\delta(n_{i+1})),$$
which implies $u_\delta(n_i)+u_\delta(n_{i+1})\leq \frac{4}{3}$.
Since this holds for all pairs of consecutive minus sites, using \eqref{eq:udelta} we finally get $U(\delta)\leq \frac{2m}{3},$ and hence
$\lambda_\delta=1-\frac{2U(\delta)}{m+1}\geq -\frac{1}{3}.$

\textbf{Upper bound.} For the upper bound, we first consider the case where only a single minus site exists. Denote the location of this minus site by $n_1$, and let $a$ and $b$ be the distances of this minus site to $0$ and $m$ respectively. The signed harmonic property~\eqref{signed-harmonic-property} gives
$$u_\delta(n_1)=\frac{2}{4-a^{-1}-b^{-1}},\qquad U(\delta)=\frac{mu_\delta(n_1)}{2}.$$
Since $a+b=m$, we have $a^{-1}+b^{-1}\geq 4/m$, and thus $U(\delta)\geq \frac{m+1}{5}$, which implies the claimed upper bound.
Assume now there exist $k\geq 2$ minus sites. Using again \eqref{signed-harmonic-property} and the fact that $u_\delta$ is affine between consecutive minus sites, we obtain at the first minus site (the left-most)
$$u_\delta(n_1-1)=u_\delta(n_1)\Big(1-\frac{1}{a_0}\Big).$$
Inserting this into $u_\delta(n_1+1)+u_\delta(n_1-1)=2-2u_\delta(n_1)$, which follows from \eqref{signed-harmonic-eq}, we obtain
\begin{equation}\label{eq-n1+1}
    u_\delta(n_1+1)=2-\Big(3-\frac{1}{a_0}\Big)u_\delta(n_1).
\end{equation}
Apply \eqref{signed-harmonic-eq} at $n_1+1$. If $\delta(n_1+1)=1$, then $u_\delta(n_1)+u_\delta(n_1+2)=2u_\delta(n_1+1)$, which together with $u_\delta\leq 1$ implies $2u_\delta(n_1+1)\leq u_\delta(n_1)+1$.
By \eqref{eq-n1+1}, this inequality becomes $4-2(3-a_0^{-1})u_\delta(n_1)\leq u_\delta(n_1)+1$, from which it follows 
$u_\delta(n_1)\geq \frac{3}{7-2a_0^{-1}}$.
Analogous calculations give, in the case $\delta(n_1+1)=-1$, the inequality 
$u_\delta(n_1)\geq \frac{2}{5-2a_0^{-1}}$,
and the two previous inequalities together imply $\frac{a_0 u_\delta(n_1)}{2}\geq\frac{a_0}{5}+\frac{2}{25}$. Analogously for the right-most minus site, we obtain $\frac{a_k u_\delta(n_k)}{2}\geq\frac{a_k}{5}+\frac{2}{25}$.
Consider now two consecutive intermediate minus sites $n_i,n_{i+1}$ with $1\leq i \leq k-1$. Then at $n_i$ we have
$u_\delta(n_i-1)+u_\delta(n_i+1)=2-2u_\delta(n_i),$
which together with $u_\delta\leq 1$ yields
$$u_\delta(n_i+1)\geq 1-2u_\delta(n_i),$$
and similarly $u_\delta(n_{i+1}-1)\geq1-2u_\delta(n_{i+1})$. Adding both equations and rearranging gives
$$2\left(u_\delta(n_i)+u_\delta(n_{i+1})\right)+u_\delta(n_i+1)+u_\delta(n_{i+1}-1)\geq 2.$$
Using affinity of $u_\delta$, we have $u_\delta(n_i+1)+u_\delta(n_{i+1}-1)=u_\delta(n_i)+u_\delta(n_{i+1}),$ and thus $u_\delta(n_i)+u_\delta(n_{i+1})\geq 2/3$.
Hence, every interior interval contributes at least $a_i/3$ to the sum in $U(\delta)$, therefore
$$U(\delta)\geq \frac{a_0+a_k}{5}+\frac{4}{25}+\frac{1}{3}\sum_{i=1}^{k-1}a_i\geq \frac{m+1}{5},$$ and this proves the claimed upper bound.
\end{proof}

The next proposition shows that the upper bound $3/5$ can in fact be realized asymptotically.

\begin{proposition}
\label{prop:upper-eigenvalue-sharpness}
For every $m\geq3$ there is a nonconstant signed harmonic pair $(\delta,h)$ with
\begin{equation}\label{eq:sharp-eigenvalue-family}
  \lambda_\delta=\frac{3m^2-9m+4}{(m+1)(5m-12)}=\frac35-\frac{8(3m-7)}{5(m+1)(5m-12)},
\end{equation}
and consequently $\lim_{m\to\infty}\lambda_\delta=3/5$.

\end{proposition}

\begin{proof}
Take two adjacent minus sites at the left boundary:
\[
  \delta(1)=\delta(2)=-1,   \qquad  \delta(x)=1,\quad 3\leq x\leq m-1.
\]
Define a function $u_\delta$, such that for $h_\delta=1-2u_\delta$, the pair $(\delta,h_\delta)$ is a signed harmonic pair. Let $u_\delta(0)=u_\delta(m)=0$ and
\[
  u_\delta(1)=\frac{2(2m-5)}{5m-12},  \qquad  u_\delta(x)=\frac{2(m-x)}{5m-12},
  \quad 2\leq x\leq m-1.
\]
The function $u_\delta$ is affine on $\{2,\ldots,m\}$, and a direct calculation at the two minus sites gives 
\[
  \Delta u_\delta(1)=2-4u_\delta(1),  \qquad \Delta u_\delta(2)=2-4u_\delta(2).
\]
Thus for $h_\delta=1-2u_\delta$, the pair $(\delta,h_\delta)$ defines a signed harmonic pair. Summing $u_\delta$ finally gives
\[
  \sum_{k=1}^{m-1} u_\delta(k) =\frac{m^2+m-8}{5m-12},
\]
which yields \eqref{eq:sharp-eigenvalue-family} for the associated eigenvalue.
\end{proof}
The two previous propositions immediately yield the second part of Theorem~\ref{thm:main1}.
\begin{proof}[Proof of Theorem \ref{thm:main1}~(ii)]
    The claim follows directly from Propositions \ref{prop:eigenvalue-bound} and \ref{prop:upper-eigenvalue-sharpness}.
\end{proof}

\subsection{Completeness of the eigenfunctions}

In this section we analyze the eigenfunctions of the driven-dissipative sandpile chain obtained as multiplicative observables. More precisely, we investigate whether they form a basis of the function space $\Sigma_m$, or this construction cannot yield a complete basis of eigenfunctions.
As shown below, the answer to this question depends strongly on the geometry of the underlying graph, for instance on the integers $\Z$, this depends on the size of the interval.
We prove first that the multiplicative observables do not form a complete basis  whenever the length of the interval is divisible by $4$.

\begin{proposition}
\label{prop:multiplicative-family-dependent}
If $m$ is divisible by $4$, then the multiplicative observables $f_\delta$ obtained from the $2^{m-1}$ sign functions $\delta$ are linearly dependent.
\end{proposition}
\begin{proof}
Write $m=4q$ and set $j=q+1$. Define the sign function $\delta:I_m\to\{-1,1\}$ as
\[
  \delta(1)=-1,  \qquad  \delta(x)=1,\quad 2\leq x\leq m-1.
\]
Solving the signed harmonic property \eqref{signed-harmonic-property} for this sign function, with boundary conditions $h_\delta(0)=h_\delta(m)=1$ yields the signed harmonic function $h_\delta:\{0,\ldots,m\} \to [-1,1]$ with $ h_\delta(x)=\frac{4x-m-4}{3m-4}$ for $1\leq x\leq m-1$.
Moreover, $h_\delta(j)=\frac{4(q+1)-4q-4}{12q-4} =0$.
Let $\delta'$ be another sign function which agrees with $\delta$ except that $\delta'(j)=-1$. Since $h_\delta(j)=0$, changing the sign at $j$ does not change the signed harmonic property.
Hence both $(\delta,h_\delta)$ and $(\delta',h_{\delta'})$ are signed harmonic pairs with $\delta\neq\delta'$, and they produce exactly the same $f_\delta(\eta)=\prod_{x\in I_m}h_\delta(x)^{\eta(x)}$. Since the two distinct sign functions $\delta$ and $\delta'$ give the same multiplicative observable, the resulting family $\{f_\delta\}_\delta$ of multiplicative observables contains at most $2^{m-1}-1$ distinct functions. It is therefore linearly dependent and cannot span $\R^{\Sigma_m}$, whose dimension is $|\Sigma_m|=2^{m-1}$.
\end{proof}

If $m$ is not divisible by $4$, the multiplicative observables are indeed linearly independent and form a complete basis. To show this, we first prove that for any sign configuration $\delta$, the associated signed harmonic function $h_\delta$ is non-zero at every vertex.

\begin{lemma}\label{lem:zero-sign-harm}
Let $(\delta,h)$ be a signed harmonic pair. If $h(j)=0$ for some $j\in I_m$, then $4$ divides $m$. Consequently, if $4\nmid m$, then $\prod_{x\in I_m}h(x)\neq0$ for every signed harmonic pair.
\end{lemma}
\begin{proof}
Suppose $h(j)=0$ for some $j \in I_m$. On the interval $\{0,\ldots,j\}$, define
\[
  a_0=0,   \qquad a_1=1, \qquad a_{k+1}=2\delta(k)a_k-a_{k-1},
  \quad 1\leq k<j.
\]
The signed harmonic function $h$ satisfies the same recurrence. Hence the discrete Wronskian of $h(k)$ and $a_k$ defined as $ W_k:=a_kh(k-1)-a_{k-1}h(k)$ is constant in $k$. Since $W_1=h(0)=1$ and $W_j=a_jh(j-1)$, we obtain $ h(j-1)=\frac1{a_j}$. For the right interval $\{j+1,\cdots,m\}$, define
\[
  b_0=0,  \qquad b_1=1,  \qquad b_{k+1}=2\delta(m-k)b_k-b_{k-1},
  \quad 1\leq k<m-j.
\]
Applying the same argument as above to the function $k\mapsto h(m-k)$ yields $h(j+1)=\frac1{b_{m-j}}$. Since the signed harmonic property for $h$ at the zero $h(j)$ gives $h(j-1)+h(j+1)=0$, we obtain $b_{m-j}=-a_j$. By induction on $k$ we obtain $a_k\equiv k\pmod4$ and $ b_k\equiv k\pmod4$ because multiplying by $2\delta(\cdot)$ is the same as multiplying by $2 \pmod4$. Therefore $m-j\equiv-j\pmod4$ so $4\mid m$.
\end{proof}

From this, we immediately obtain that the mapping $\delta\mapsto h_\delta$, which assigns to every sign configuration its unique signed harmonic function with values $1$ at the boundary, is injective.

\begin{proposition}\label{prop:signed-mapping-injective}
    Suppose $4\nmid m$. Then the map $\delta\mapsto h_\delta$ from sign configurations to signed harmonic functions with boundary value $1$ is injective.
\end{proposition}
\begin{proof}
    Let \(\delta\neq\delta'\), and suppose for contradiction that \(h_\delta=h_{\delta'}=:h\). Choose \(x\in I_m\) such that \(\delta(x)\neq\delta'(x)\). Since \(h\) satisfies the signed harmonic property \eqref{signed-harmonic-property} for both sign configurations,
\[
\delta(x)h(x)
=\frac{h(x-1)+h(x+1)}2
=\delta'(x)h(x).
\]
Consequently, $(\delta(x)-\delta'(x))h(x)=0$, and since
\(\delta(x)\neq\delta'(x)\), we obtain \(h(x)=0\), contradicting Lemma \ref{lem:zero-sign-harm}.
\end{proof}

Using this proposition, we can finally prove the last part of Theorem \ref{thm:main1}. Notice that even though the mapping $\delta\mapsto h_\delta$ is injective, this does not imply that the associated multiplicative observables must be linearly independent. For showing this, we use the fact that the multiplicative observables are eigenfunctions of all addition operators $A_x$ for $x\in I_m$.

\begin{definition}[Addition operator]
\label{def:addition-operator}
For $x\in I_m$, the addition operator $A_x$ acts on functions $f:~\Sigma_m\to\R$ by 
\begin{equation}\label{eq:addition-operator}
  (A_xf)(\eta)  :=\E\left[f\bigl((\eta+\mathbbm{1}_x)^\circ\bigr)\right], \qquad \eta \in \N^V.
\end{equation}
For the two sinks, we set $A_0=A_m=I$.
\end{definition}
Notice that the transition matrix of the driven-dissipative stochastic sandpile can be written as  $ P_m=\frac1{m+1}\sum_{x=0}^{m}A_x$.
Given a signed harmonic pair $(\delta, h)$ and $f_h$ the multiplicative observable corresponding to $h$, Proposition \ref{prop:stabilization-invariance} implies that $(A_xf_h)(\eta)=h(x)f_h(\eta)$.

\begin{proof}[Proof of Theorem \ref{thm:main1}~(iii)]
    By Proposition \ref{prop:multiplicative-family-dependent}, for $4\mid m$ the multiplicative observables are linearly dependent. Consider the case where $4\nmid m$, and assume the multiplicative observables are linearly dependent. Choose a nontrivial linear dependence
\begin{align}\label{eq:linear-dependence}
\sum_{\gamma\in S}c_\gamma f_\gamma=0,
\end{align}
where \(S\subset \{-1,1\}^{I_m}\) contains as few elements as possible, and every coefficient \(c_\delta\) is nonzero. Since \(f_\gamma(\textbf{0})=1\) (with \(\textbf{0}\) being the configuration identically equal to zero on \(I_m\)), the set \(S\) must contain at least two elements. Choose distinct \(\delta,\delta'\in S\). By Proposition \ref{prop:signed-mapping-injective} we have \(h_\delta\neq h_{\delta'}\), so there exists \(x\in I_m\) such that $h_\delta(x)\neq h_{\delta'}(x)$. By Proposition \ref{prop:stabilization-invariance}, we have $A_xf_\gamma=h_\gamma(x)f_\gamma$. Applying \(A_x-h_\delta(x)I\) to \eqref{eq:linear-dependence} gives
\[
\sum_{\gamma\in S\setminus\{\delta\}}
c_\gamma\bigl(h_\gamma(x)-h_\delta(x)\bigr)f_\gamma=0,
\]
and this is a nontrivial linear dependence, because the coefficient of \(f_{\delta'}\) is nonzero. Since it involves strictly fewer elements than \eqref{eq:linear-dependence}, it contradicts the minimality of \(S\). Thus the family of functions \(\mathcal F_m=\{f_\delta:\delta\in\{-1,1\}^{I_m}\}\) is linearly independent. Since $|\mathcal F_m|=2^{m-1}=\dim\mathbb R^{\Sigma_m}$, it forms a basis.
\end{proof}

\section{Mixing time of the driven-dissipative chain}

The focus of this section is on the mixing time of the driven-dissipative stochastic sandpile. In view of Theorem \ref{thm:main1}, it might seem natural to use the description of the eigenfunctions via multiplicative observables in order to obtain bounds on the mixing time. Unfortunately the eigenfunctions of the driven-dissipative chain do, in general, not form an orthonormal basis, and thus standard mixing time estimates cannot be applied directly.  To circumvent this issue, we  couple the driven-dissipative chain with another chain called \textit{the sign random walk}, which we now introduce. We define the sign random walk using the half-toppling dynamics introduced in Section \ref{sec:prelim}. As shown below, the multiplicative observables are also used to describe the eigenfunctions of the sign random walk, and thus the eigenvalues coincide with those of the driven-dissipative stochastic sandpile. However, the eigenfunctions of the sign random walk form an orthonormal basis  with respect to the inner product formed by the sign random walk's stationary distribution. Therefore, for the sign random walk we can use the spectral properties in order to derive mixing estimates, and ultimately we will transfer the estimates to the driven-dissipative stochastic sandpile.

\subsection{Sign random walks}

Recall that in the half-toppling dynamics, we no longer require two particles to move together during a toppling, but we split the topplings in half and allow single particles to perform random walk moves. So on top of the current particle configuration, we enlarge the state space by keeping track of the number of half-topplings per site, such that we can eventually complete all half-topplings to full topplings. The important fact is that any site with a single particle on it, that has performed an odd number of topplings, is still allowed to fire the remaining particle. We encode the half-toppling dynamics in the sign random walk $(\sigma_n)_n$, which keeps track only of the parity of the odometer.
Consider the set
\[
  \mathcal G_m=\{-1,1\}^{I_m}=\{\sigma:I_m\to\{-1,1\}\},
\]
viewed as a group under pointwise multiplication, and denote by $\nu_m$ the uniform measure on $\mathcal G_m$. We introduce a random variable $V$ which encodes the parity of the visited sites. Choose $X$ uniformly at random from $\{0,1,\ldots,m\}$. If $X$ is either $0$ or $m$, put $V=0$. Otherwise start a simple random walk $(Y_n)_{n\in \N}$ at $X$, and kill it on reaching $\{0,m\}$. Set
\begin{equation}\label{eq:parity-increment}
  V(x)=\sum_{n=0}^{\tau-1}\mathbbm1_{\{Y_n=x\}}\pmod2
  \qquad \text{ and } \qquad 
  \tau=\inf\{n:Y_n\in\{0,m\}\}.
\end{equation}
Thus $V(x)=1$ when the killed walk visits $x$ an odd number of times, and $V(x)=0$ otherwise, so the random vector $V$ keeps track of the parity of the number of visits.
We introduce next a sign function $\varepsilon_V$ which equals $-1$ at the sites visited an odd number of times and $1$ at the remaining sites. Formally, set
\[
  \varepsilon_V(x):=(-1)^{V(x)},  \qquad x\in I_m.
\]
With the ingredients introduced above, we can finally define a Markov chain with state space $\mathcal{G}_m$, that we call \emph{the sign random walk}. Suppose the current state is $\sigma_n$. First choose a site $X_{n+1}$ uniformly at random from $\{0,1,\ldots,m\}$ and independent of everything else. If $X_{n+1}$ is a sink, then $V_{n+1}=0$ and the state does not change. If $X_{n+1}\in I_m$, run an independent simple random walk starting from $X_{n+1}$ until it reaches a sink and record the random vector of parities $V_{n+1}$. The next state is obtained as
\[
  \sigma_{n+1}(x)
  =
  \begin{cases}
    -\sigma_n(x), & \text{ if } V_{n+1}(x)=1,\\
    \phantom{-}\sigma_n(x), & \text{ if }V_{n+1}(x)=0.
  \end{cases}
\]
Thus one step remembers only whether the random walk visited each site an odd or even number of times. We can formulate this additional Markov chain with the help of the sign function $\varepsilon_{V}$.

\begin{definition}[The sign random walk]\label{def-signed-rw}
Given $\sigma_n\in\mathcal{G}_m$, choose a site $X_{n+1}$ in $\{0,\ldots,m\}$ uniformly at random, perform a simple random walk from $X_{n+1}$ until exiting $I_m$, and let $V_{n+1}$ be the vector of parities at time $n+1$. Set the sign function at time $n+1$ to be $\varepsilon_{V_{n+1}}(x)=(-1)^{V_{n+1}(x)}$ and let $  \sigma_{n+1}=\sigma_n\varepsilon_{V_{n+1}}$. We call $(\sigma_n)_{n\in \mathbb N}$ the sign random walk and denote by $Q_m$ its transition matrix.
\end{definition}

This definition of the sign random walk immediately  implies that the sign walk is a random walk on the finite group $\mathcal{G}_m$: the next state of the  chain is obtained by multiplying the current state with a random increment  $\varepsilon_{V_{n}}$ that is independent of the current state. We can thus use characters and group representation theory to analyze the sign random walk, similarly as is done for abelian sandpiles in \cite{JerisonLevinePike2019}. The next lemma shows that the sign random walk is reversible.

\begin{lemma}
\label{lem:sign-walk-reversible}
The sign random walk  $(\sigma_n)_{n\in \N}$ with transition matrix $Q_m$ is reversible with respect to the uniform probability measure $\nu_m$ on $\mathcal G_m$. Consequently, $\nu_m$ is a stationary measure for $Q_m$.
\end{lemma}
\begin{proof}
    Every element of $\mathcal{G}_m$ is its own inverse and the group operation is commutative, therefore
    $$Q_m(\sigma,\sigma')=\mathbb{P}(\varepsilon_V=\sigma^{-1}\sigma')=\mathbb{P}\big(\varepsilon_V=(\sigma')^{-1}\sigma\big)=Q_m(\sigma'\sigma),$$
    which concludes the proof.
\end{proof}
Reversibility allows us to obtain precise mixing time bounds using the eigenfunctions of the sign random walk. Using the representation of the sign random walk as a random walk on the abelian group $\mathcal{G}_m$, it suffices to find the characters of $\mathcal{G}_m$, that is the group homomorphisms from $\mathcal{G}_m$ into $\{-1,1\}$. Assign to every sign configuration $\delta\in\mathcal{G}_m$ the function defined as
$$\chi_\delta:\mathcal{G}_m\to\{-1,1\}, \ \sigma\mapsto\prod_{x\in I_m}\sigma(x)^{\frac{1-\delta(x)}{2}}.$$
In words, $\chi_\delta$ records the parity of all vertices with $\delta(x)=\sigma(x)=-1$. We show now that the functions $\chi_\delta$ are indeed the characters of $\mathcal{G}_m$.

\begin{lemma}
\label{lem:group-characters}
The functions $\{\chi_\delta:\delta\in\mathcal G_m\}$ are precisely all characters of $\mathcal G_m$, and they form an orthonormal basis of
$L^2(\nu_m)$.
\end{lemma}
\begin{proof}
Fix a sign function $\delta\in\mathcal G_m$. For $\sigma,\sigma'\in\mathcal G_m$, pointwise multiplication gives
\[
  \chi_\delta(\sigma\sigma')  =\prod_{x\in I_m}(\sigma(x)\sigma'(x))^{\frac{1-\delta(x)}2}
  =\chi_\delta(\sigma)\chi_\delta(\sigma'),
\]
hence $\chi_\delta$ is a group homomorphism and therefore a character.
Conversely, let $\chi:\mathcal G_m\to\{-1,1\}$ be any character. For $x\in I_m$, let $\iota_x\in\mathcal G_m$ be the sign function which equals $-1$ at $x$ and $1$ elsewhere, and define $  \delta_\chi(x):=\chi(\iota_x)$. Every $\sigma\in\mathcal G_m$ has the unique decomposition $\sigma=\prod_{x:\,\sigma(x)=-1}\iota_x$, so together with the homomorphism property, we obtain
\[
  \chi(\sigma)=\prod_{x:\,\sigma(x)=-1}\delta_\chi(x)=\prod_{x\in I_m}\sigma(x)^{(1-\delta_\chi(x))/2}
  =\chi_{\delta_\chi}(\sigma),
\]
thus every character is of the above form, and the indexing is unique because $\chi_\delta(\iota_x)=\delta(x)$ for every $x\in I_m$. 
Finally, independence of the coordinates under the uniform measure $\nu_m$ yields
\[
  \langle\chi_\delta,\chi_{\delta'}\rangle_{L^2(\nu_m)}=\prod_{x\in I_m}
    \frac12\sum_{s\in\{-1,1\}}s^{(1-\delta(x))/2+(1-\delta'(x))/2}
  =\mathbbm 1_{\{\delta=\delta'\}}.
\]
There are $|\mathcal G_m|=2^{m-1}$ such functions, so they form an orthonormal basis of $L^2(\nu_m)$.
\end{proof}

Consider now a sign configuration $\delta$ and its associated character $\chi_\delta$. Recall that in the sign function random walk, at each step, we choose a site  $X$ uniformly at random from $\{0,1,\ldots,m\}$. If $X$ is either $0$ or $m$, we set $V=0$. If $X$ is a nonsink vertex, we start a simple random walk $(Y_j)_j$ at $X$, and kill it on reaching $\{0,m\}$. For the killed random walk $(Y_n)_n$ with parity vector $V$, we have
$$\chi_\delta(\varepsilon_V)=\prod_{x\in I_m}\left((-1)^{V(x)}\right)^{(1-\delta(x))/2}=\prod_{x\in I_m}\delta(x)^{V(x)}=\prod_{j=0}^{\tau-1}\delta(Y_j).$$
Taking conditional expectation of a character evaluated at a single step of the random walk, we obtain exactly the representation of signed harmonic functions from the proof of Lemma~\ref{lem:uniqueness}:
\begin{align}\label{eq:exp-of-character} \qquad h_\delta(x):=\mathbb E_x\bigg[\prod_{j=0}^{\tau-1}\delta(Y_j)\bigg]=\mathbb{E}[\chi_\delta(\varepsilon_V)\;\vert\;Y_0=x], \quad x \in I_m.
\end{align}
Setting $h_\delta(x):=\mathbb{E}[\chi_\delta(\varepsilon_V)\;\vert\;Y_0=x]$ for $x \in \{0,m\}$, we have $h_\delta(0)=h_\delta(m)=1$. So $(\delta,h_\delta)$ is  a signed harmonic pair as introduced 
in \eqref{signed-harmonic-property} with corresponding multiplicative observable $f_{h_{\delta}}$ as in Definition~\ref{def-multiplicative observables}. 
This explains why the eigenvalues of the sign random walk coincide with the eigenvalues of the driven-dissipative chain. Recall that, by Lemma \ref{lem:uniqueness}, for every sign function $\delta$, there exists a unique function $h_\delta$ which is $1$ on the boundary, such that $(\delta,h_\delta)$ is a signed harmonic pair. Furthermore, $\lambda_\delta=(m+1)^{-1}\sum_{x=0}^mh_\delta(x)$ is an eigenvalue of the driven-dissipative sandpile operator $P_m$ with corresponding eigenfunction $f_{h_\delta}$.

\begin{lemma}
\label{lem:common-eigenvalue}
For every $\delta\in\mathcal G_m$, the character $\chi_\delta$ is an
eigenfunction of $Q_m$ with eigenvalue $\lambda_{h_\delta}$:
\begin{equation*}\label{eq:eigenvalue-Qm}
  Q_m\chi_\delta=\lambda_{h_\delta}\chi_\delta.
\end{equation*}
\end{lemma}
\begin{proof}
Let $\delta$ be a sign function, $\chi_\delta$ its associated character and let $X$, $V$ and $(Y_n)_n$ be as above. Equation \eqref{eq:exp-of-character} gives
\[
 h_\delta(x)=\begin{cases}
     \E\bigl[\chi_\delta(\varepsilon_V)\mid Y_0=x\bigr],&\quad 1\leq x\leq m-1\\1, &\quad x \in \{0,m\},
 \end{cases} 
 \]
and averaging over the uniform choice of the starting point of the random walk yields
\[
  \E\big[\chi_\delta(\varepsilon_V)\big]=\frac1{m+1}\sum_{x=0}^{m}h_\delta(x)
  =\lambda_{h_\delta}.
\] 
This together with $\chi_\delta(\sigma\varepsilon_V)
=\chi_\delta(\sigma)\chi_\delta(\varepsilon_V)$ (since $\chi_\delta$ is a homomorphism) gives
\[
\begin{aligned}
  (Q_m\chi_\delta)(\sigma)
  &=\E\big[\chi_\delta(\sigma\varepsilon_V)\big]
  =\E\big[\chi_\delta(\sigma)\chi_\delta(\varepsilon_V)\big]
  =\chi_\delta(\sigma)\E\big[\chi_\delta(\varepsilon_V)\big]\\
  &=\chi_\delta(\sigma)\frac1{m+1}\sum_{x=0}^{m}h_\delta(x)=\lambda_{h_\delta}\chi_\delta(\sigma),
\end{aligned}
\]
which proves the claim.
\end{proof}

So we have shown that $P_m$ and $Q_m$ have the same eigenvalues and thus the same spectral gaps, but $Q_m$ is both reversible, aperiodic, and its eigenvectors (the characters) form an orthonormal basis of $L^2(\nu_m)$, for which we can apply spectral bounds on the mixing time.

\begin{proposition}\label{prop:spectral-gap-additional-walk}
 Let $\gamma_m:=1-\max_{\delta\not\equiv1}\lambda_{\delta}$ and $\gamma_m^{\mathrm{abs}}=1-\max_{\delta\not\equiv1}|\lambda_{\delta}|$
be the spectral gap and the absolute spectral gap of $Q_m$, respectively.
Then $  \gamma_m\geq\gamma_m^{\mathrm{abs}}\geq\frac25$,
and these bounds are asymptotically sharp in the sense that $ \lim_{m\to\infty}\gamma_m=\lim_{m\to\infty}\gamma_m^{\mathrm{abs}}=\frac25$.
For the mixing time of  $Q_m$, for every $n\geq0$, we have
\begin{equation}\label{eq:mixing-Qm}
  \max_{\sigma\in\mathcal G_m}
  \|Q_m^n(\sigma,\cdot)-\nu_m\|_{\mathrm{TV}}\leq\frac12\sqrt{2^{m-1}-1}\Big(\frac35\Big)^n.
\end{equation}
\end{proposition}
\begin{proof}
The claim about the spectral gap and asymptotic sharpness follows directly from Theorem~\ref{thm:main1} together with Lemma \ref{lem:common-eigenvalue}. For the upper bound on the worst-case total variation distance estimate, we can use the spectral decomposition techniques for reversible Markov chains to obtain
\[
  \Big\|\frac{Q_m^n(\sigma,\cdot)}{\nu_m}-1\Big\|_{L^2(\nu_m)}^2
  =\sum_{\delta\not\equiv1}|\lambda_{\delta}|^{2n}\chi_\delta(\sigma)^2
  =\sum_{\delta\not\equiv1}|\lambda_{\delta}|^{2n}
  \leq\bigl(2^{m-1}-1\bigr)\Big(\frac35\Big)^{2n},
\]
which together with the Cauchy-Schwarz inequality yields
\begin{align*}
     \|Q_m^n(\sigma,\cdot)-\nu_m\|_{\mathrm{TV}}=\frac12
    \left\|\frac{Q_m^n(\sigma,\cdot)}{\nu_m}-1\right\|_{L^1(\nu_m)}
  \leq\frac12\left\|\frac{Q_m^n(\sigma,\cdot)}{\nu_m}-1
    \right\|_{L^2(\nu_m)}\leq \frac12\sqrt{2^{m-1}-1}\Big(\frac35\Big)^n.
\end{align*}
By taking the maximum over all $\sigma$, the claim follows.
\end{proof}

\subsection{Coupling to the sign random walk}

We couple here, by using half-topplings, the sign random walk with the driven-dissipative stochastic sandpile, in order to transfer the mixing behaviour of sign walks to the stochastic sandpile setting.  Fix a sign configuration $\sigma\in\mathcal{G}_m$, and consider the initial state $(\mathbf{1},\frac{1-\sigma}{2})$, where $\mathbf{1}$ denotes the particle configuration with exactly one particle at each site of $I_m$ and $\frac{1-\sigma(x)}{2}$ is the parity of the odometer at $x\in I_m$. Denote by $\mathbf{1}^{\sigma} \in \Sigma_m$ the configuration obtained by stabilizing $(\mathbf{1},\frac{1-\sigma}{2})$ via
legal half-topplings as described in Section \ref{sec:prelim} and let $\Lambda_m(\sigma, \cdot)$ be the probability distribution of~$\mathbf{1}^\sigma$. Thus, $\Lambda_m$ acts on probability measures $\mu$ on $\mathcal G_m$ as following
\[
  (\mu\Lambda_m)(\eta)=\sum_{\sigma\in\mathcal G_m} \mu(\sigma)\Lambda_m(\sigma,\eta), \qquad \eta \in \Sigma_m.
\]
The exact-sampling theorem \cite[Theorem~2.3]{campailla2026stochasticsandpilemodelexact} can be rewritten as below, describing the connection between the sign random walk and the driven-dissipative Markov chain. 
Write $\mathbf{+}$ for the constant sign function equal to $1$.
\begin{proposition}
\label{prop:operators-commute}
The following holds:
\begin{equation*}\label{eq:commute}
  Q_m\Lambda_m=\Lambda_mP_m,
  \qquad
  \Lambda_m(\mathbf{+},\cdot)=\mathbbm{1}_{\mathbf1},
  \qquad
  \nu_m\Lambda_m=\pi_m,
\end{equation*}
where $\pi_m$ is the stationary distribution of $P_m$.
\end{proposition}
\begin{proof}
For the first identity, fix $\sigma\in\mathcal G_m$ and start with one particle at every site, initial odometer parity $\frac{1-\sigma}2$, and fresh instruction stacks. Choose an addition site $X$ uniformly at random from $\{0,1,\ldots,m\}$ and add one particle there. Consider the following two legal sequences of half-topplings, both of which stabilize \((\mathbf{1}+\mathbbm{1}_X, \frac{1-\sigma}{2})\).
First, we ignore the extra particle at $X$ and stabilize \((\mathbf{1}, \frac{1-\sigma}{2})\) using an arbitrary legal sequence of half-topplings. This yields a stable state \((\mathbf{1}^\sigma,H_1)\) where $H_1(x)$ is even for every $x\in I_m$ and $\mathbf{1}^\sigma$ has distribution \(\Lambda_m(\sigma,\cdot)\). Then we stabilize $(\mathbf{1}^\sigma+\mathbbm{1}_X,H_1)$ via legal half-topplings, which corresponds to one step of the driven-dissipative Markov chain. The resulting stable configuration has probability distribution 
\[
  (\Lambda_mP_m)(\sigma,\eta)=\sum_{\xi\in\Sigma_m}\Lambda_m(\sigma,\xi)P_m(\xi,\eta),
  \qquad \eta\in\Sigma_m.
\]
Consider another legal sequence of half-topplings to stabilize \((\mathbf{1}+\mathbbm{1}_X, \frac{1-\sigma}{2})\). We first move the added particle until it reaches one of the sinks. Since every non-sink vertex is occupied by a particle, this occurs almost surely after finitely many steps. Let $V(x)$ denote the parity of the number of visits to $x$ by the random walk of the moving particle before it reaches a sink. Once the added particle reaches a sink, the particle configuration is again \(\mathbf{1}\), while the parity of the odometer at $x$ is $H_2(x)=\frac{1-\sigma(x)}2+V(x) \pmod 2$. Thus, the associated sign function has changed from $\sigma(x)$ to the new sign function
\[
  (-1)^{\frac{1-\sigma(x)}2+V(x)}=\sigma(x)(-1)^{V(x)}=(\sigma\varepsilon_V)(x).
\]
So the sign function after the particle reached to the sink is $\sigma\varepsilon_V$, and its probability distribution is  $Q_m(\sigma,\cdot)$ in view of the Definition \ref{def-signed-rw} of the sign random walk. Therefore, stabilizing $(\mathbf{1}, H_2)$ via legal half-topplings yields a stable configuration with conditional law $\Lambda_m(\sigma\varepsilon_V,\cdot)$. We have thus constructed a legal sequence of half-topplings that stabilizes \((\mathbf{1}+\mathbbm{1}_X, \frac{1-\sigma}{2})\) whose final configuration has distribution
\[
  (Q_m\Lambda_m)(\sigma,\eta)
  =\sum_{\sigma'\in\mathcal G_m}
     Q_m(\sigma,\sigma')\Lambda_m(\sigma',\eta), \qquad \eta \in \Sigma_m.
\]
The abelian property (Lemma \ref{abelianproperty}) implies that the distribution of the stabilized configuration does not depend on which of these two legal sequences is used, which finally implies the first equation. For the second equation, note that $\Lambda_m(+,\cdot)$ starts from the full configuration with even parity at every vertex, which is already stable. Finally, combining the first equation with the fact that $\nu_m$ is stationary for $Q_m$, we obtain that~$\nu_m\Lambda_m$ is stationary for the driven-dissipative operator~$P_m$. Since the driven-dissipative chain has a unique stationary distribution, this implies the third equation.
\end{proof}

\subsection{Mixing time estimates}

We finally prove that the mixing time of the driven-dissipative sandpile chain grows linearly in the length of the interval. We consider the upper and lower bound separately, and prove non-matching bounds for the limes inferior and limes superior.

\subsubsection{Upper bound on the mixing time}

For bounding the mixing time, we have to control the worst-case total variation distance $d_m(t)$. We show that this is achieved by starting in the empty (all zero) configuration.

\begin{lemma}\label{lem:worst-case-empty}
    Denote by $\mathbf{0}$ the empty particle configuration on $I_m$. Then it holds
    $$d_m(t)=||P_m^t(\mathbf{0},\cdot)-\pi_m||_{\text{TV}}.$$
\end{lemma}
\begin{proof}
    Recall the addition operator $A_x$ from Definition \ref{def:addition-operator}. The stationary distribution $\pi_m$ of $P_m$ is also stationary for all addition operators, and in view of the abelian property, the addition operators commute with each other and with $P_m$. Define, for any stable configuration $\eta \in \Sigma_m$, the operator $C_\eta$ given by $C_\eta:=\prod_{x\in I_m} A_x^{\eta(x)}$. Then starting from the empty configuration the operator $C_\eta$ yields the configuration $\eta$, that is $\delta_{\mathbf{0}}C_\eta=\delta_\eta$, therefore
    $$P_m^t(\eta,\cdot)-\pi_m=\delta_\mathbf{0}C_\eta P_m^t-\pi_m=(\delta_\mathbf{0}P_m^t-\pi_m)C_\eta,$$
    where we have used commutativity to factor out $C_\eta$. Since Markov operators contract the total variation distance, we have
    $$||P_m^t(\eta,\cdot)-\pi_m||_{TV}\leq||P_m^t(\mathbf{0},\cdot)-\pi_m||_{TV},$$
    finishing the claim.
\end{proof}

Start now with the empty (all zero) configuration and add $s$ particles uniformly at random in $I_m$, for some $s\in \N$. By the abelian property, we can stabilize the configuration using half-topplings in the following way: move each newly added particle until it finds an empty spot in $I_m$ or reaches a sink, postponing all other half-topplings. Once the interval is full, all subsequent additions walk directly to the sink, leaving one particle at every site. Denote by $T_m$ the number of particles it takes to fill the interval $I_m$. Conditionally on the event $\{T_m\leq s\}$, the configuration after placing~$s$ particles is $\mathbf{1}$, with some random sign configuration $\sigma_s$. Since~$s$ is deterministic, all subsequent instructions are fresh, therefore the next $t \in \N$ additions followed by stabilization have conditional law
$Q_m^t(\sigma_s,\cdot)\Lambda_m$.
Using $\nu_m\Lambda_m=\pi_m$ together with the upper bound from \eqref{eq:mixing-Qm} we obtain, on the event $\{T_m\leq s\}$,
\[
  \|Q_m^t(\sigma_{s},\cdot)\Lambda_m-\pi_m\|_{\mathrm{TV}}\leq
  \|Q_m^t(\sigma_{s},\cdot)-\nu_m\|_{\mathrm{TV}}
  \leq\frac12\sqrt{2^{m-1}-1}\Big(\frac35\Big)^t.
\]
On the event $\{T_m> s\}$, the total variation distance between $P_m^{t+s}$ and $\pi_m$ is at most one. Combining this with Lemma~\ref{lem:worst-case-empty}, we obtain
\begin{equation}
\begin{aligned}\label{eq:upper-bound-worst-case}
d_m(s+t)=||P_m^{s+t}(\mathbf{0},\cdot)-\pi_m||_{\text{TV}}&\leq \mathbb{P}(T_m>s)+  \mathbb{P}(T_m\leq s) \|Q_m^t(\sigma_{s},\cdot)\Lambda_m-\pi_m\|_{\mathrm{TV}}\\&\leq \mathbb{P}(T_m>s)+ \frac12\sqrt{2^{m-1}-1}\Big(\frac35\Big)^t.
\end{aligned}
\end{equation}
It remains to estimate the probability of not filling the interval within the first $s$ particle additions.

\begin{lemma}\label{lem:filling-estimate}
    It holds $\mathbb{E}T_m\leq 2m$.
\end{lemma}
\begin{proof}
    Fix a site $z\in I_m$, and consider a simple random walk $(Y_n)_{n\in\N}$  killed at the boundary $\{0,m\}$. Denote by $\tau_z$ the time it takes the random walk to visit $z$. Writing  $p_z(y)=\mathbb{P}_y(\tau_z<\infty)$, a gambler's ruin estimate gives
    $$\sum_{y=0}^m p_z(y)=\sum_{y=1}^z \frac{y}{z}+\sum_{y=z+1}^{m-1}\frac{m-y}{m-z}=\frac{m}{2},$$
    which does not depend on $z$. Therefore, the probability to visit $z$ starting from a uniform initial vertex is $m/(2m+2)$, which does not depend on $z$. In order to fill the interval, if it is not yet full, we can choose any of the remaining holes $z$ (zero sites). If a random walk started from the next particle's location hits $z$ before visiting the sink, then it must fill some hole (possibly different from $z$), thus
    $$\mathbb{P}(\text{next particle addition fills a hole}\;\vert\;\text{not filled})\geq \frac{m}{2m+2}.$$
    Since at most $m-1$ successful additions are needed, we thus have
    $$T_m\leq_{\text{stoch}}\sum_{j=1}^{m-1} G_j,\qquad (G_j)_j\text{ are i.i.d.\ with distribution Geom}\Big(\frac{m}{2m+2}\Big),$$
    and this implies the claim by taking expectations.
\end{proof}

We can now prove an upper bound on the mixing time that is linear in $m$.

\begin{proposition}\label{prop:upper-bound-mixing}
    For $\varepsilon\in (0,1)$, it holds
    $$t_{\text{mix}}^{(m)}(\varepsilon)\leq \bigg\lceil\frac{ 4m}{\varepsilon}\bigg\rceil+\bigg\lceil\frac{\frac{m-1}{2}\log 2-\log\varepsilon}{\log(5/3)}\bigg\rceil=O_\varepsilon(m).$$
\end{proposition}
\begin{proof}
    Fix $\varepsilon\in(0,1)$, and set $s=\lceil 4m/\varepsilon\rceil.$ Markov's inequality together with Lemma \ref{lem:filling-estimate} implies $\mathbb{P}(T_m>s)\leq \varepsilon/2$. Setting
    $$t=\bigg\lceil\frac{\frac{m-1}{2}\log 2-\log\varepsilon}{\log(5/3)}\bigg\rceil,$$
    yields $\frac12\sqrt{2^{m-1}-1}\Big(\frac35\Big)^t\leq \varepsilon/2$. This together with \eqref{eq:upper-bound-worst-case} implies that $d_m(s+t)\leq \varepsilon$, from which the claimed upper bound follows.
\end{proof}

\subsubsection{Lower bound on the mixing time}

To prove a linear lower bound on the mixing time, we show that the average particle density in stationarity is bounded away from $0$. After having this proven, then starting from the empty configuration, we need to add a linear amount of particles until we reach the stationary density, which gives a linearly growing lower bound on the mixing time. We start by showing that the stationary distribution is pointwise monotone.

\begin{lemma}\label{lem:stationary-monotone}
    If $\eta,\eta'$ are stable particle configurations on $I_m$ such that $\eta'\geq\eta$ pointwise, then $\pi_m(\eta')\geq \pi_m(\eta).$
\end{lemma}
\begin{proof}
    Fix a stable configuration $\eta$ with $\eta(x)=0$ for some $x\in I_m$, and  denote by $\eta^x$ the configuration that agrees with $\eta$ everywhere, except at $x$ where $\eta^x(x)=1$. Recall the Definition \ref{def:addition-operator} of the addition operator $A_x$, and that $\pi_m$ is stationary for the addition operators, i.e.~$\pi_m(A_x f)=\pi_m(f)$. Since it holds  $(A_x \mathbbm{1}_{\eta^x})(\eta)=1$, we have
    $$\pi_m(\eta^x)=\pi_m (A_x \mathbbm{1}_{\eta^x})\geq \pi_m(\eta)(A_x \mathbbm{1}_{\eta^x})(\eta)=\pi_m(\eta),$$
    and the claim follows by iteratively filling all sites $x\in I_m$ where $\eta(x)=0<1=\eta'(x)$.
\end{proof}

We next use this monotonicity to compare the stationary distribution with a product Bernoulli measure.
\begin{proposition}\label{prop:coupling-bernoulli}
The stationary distribution $\pi_m$ stochastically dominates the product Bernoulli measure with parameter $1/2$, that is 
$\pi_m\geq_{\text{stoch}}\text{Ber}(1/2)^{\otimes (m-1)}$.
\end{proposition}
\begin{proof}
Fix $\eta\in \Sigma_m$, $x\in I_m$ and a configuration $\zeta\in\{0,1\}^{I_m\setminus\{x\}}$. Let $\eta_0$ and $\eta_1$ be the two configurations that agree with $\zeta$ outside $x$ and satisfy $\eta_0(x)=0$ and $\eta_1(x)=1$. By Lemma \ref{lem:stationary-monotone} $\pi_m(\eta_1)\geq\pi_m(\eta_0)$, and it holds
\[
\pi_m\big(\eta(x)=1\,\mid \,\eta|_{I_m\setminus\{x\}}=\zeta\big) =\frac{\pi_m(\eta_1)}{\pi_m(\eta_0)+\pi_m(\eta_1)}\geq\frac12.
\]
We now construct a coupling. Reveal the sites successively in the order $1,\ldots,m-1$, and define $q_j=\pi_m(\eta(j)=1\;\vert\;\eta(1),\cdots,\eta(j-1))$.
By conditioning on the unrevealed sites and using the preceding conditional probability bound, we have $q_j\geq\frac12$ for every $j=1,\ldots,m-1$.
Let $U_1,\ldots,U_{m-1}$ be independent random variables uniformly distributed on $[0,1]$. Set
\[
\eta(j)=\mathbbm{1}_{\{U_j\leq q_j\}},
\qquad
\xi(j)=\mathbbm{1}_{\{U_j\leq 1/2\}},
\qquad j=1,\ldots,m-1.
\]
By the previous construction, $\eta$ has distribution $\pi_m$. Moreover, the random variables $\xi(1),\ldots,\xi(m-1)$ are independent Bernoulli random variables with parameter $1/2$. Thus $\xi\sim\operatorname{Ber}(1/2)^{\otimes(m-1)}$. Since $q_j\geq1/2$, the construction also gives $\eta(j)\geq\xi(j)$ for every $j\in I_m$. Therefore $\eta\geq\xi$ coordinatewise almost surely, which proves the stochastic domination.
\end{proof}

From this we obtain the following tail estimate, by comparing a stationary configuration with independent Bernoulli random variables, and using a lower-tail estimate for the binomial distribution.
\begin{corollary}\label{cor:tail-estimate}
    For a random configuration $\eta \in \Sigma_m$ with $\eta\sim \pi_m$, denote by $S_m=~\sum_{x\in I_m}\eta(x)$ the total number of particles in $I_m$. Then, for every $\delta>0$
\[
\pi_m\Big(S_m\leq\Big(\frac12-\delta\Big)(m-1)\Big)\leq\exp\left(-2\delta^2(m-1)\right).
\]
\end{corollary}

\begin{proof}
By Proposition \ref{prop:coupling-bernoulli}, there exists a coupling of $\eta\sim\pi_m$ and $\xi\sim\operatorname{Ber}(1/2)^{\otimes(m-1)}$ such that
$\eta\geq\xi$ coordinatewise. In particular, $S_m\geq S_m(\xi)$, where $S_m(\xi)=\sum_{x\in I_m}\xi(x)$. Hence
\[
\pi_m\Big(S_m\leq\Big(\frac12-\delta\Big)(m-1) \Big)\leq \mathbb{P}\Big(S_m(\xi)\leq \Big(\frac12-\delta\big)(m-1)\Big).
\]
Since $S_m(\xi)$ has the binomial distribution $\operatorname{Bin}(m-1,1/2)$, Hoeffding's inequality yields
\[
\mathbb{P}\Big(S_m(\xi)\leq \Big(\frac12-\delta\Big)(m-1)\Big) \leq\exp\left(-2\delta^2(m-1)\right),
\]
and this proves the claim.
\end{proof}

We can now combine these observations to derive a lower bound on the mixing time.
\begin{proposition}\label{prop:lower-bnd-mixing}
    For all $\varepsilon\in (0,1)$ it holds $\liminf_{m\to\infty}\frac{t_{\text{mix}}^{(m)}(\varepsilon)}{m-1}\geq \frac{1}{2}.$
\end{proposition}
\begin{proof}
  Starting the driven-dissipative chain from the empty configuration $\mathbf0$, let $B_{m,t}$ count how many of the first $t$ particle addition sites are nonsinks and note that $B_{m,t}\sim\operatorname{Bin}\!\Big(t,\frac{m-1}{m+1}\Big)$. For any $k\in\{0,\ldots,m-1\}$, we have
\[
  P_m^t\!\Big(\mathbf0,\Big\{\zeta:\sum_{x\in I_m}\zeta(x)>k\Big\}\Big)\leq \Prob(B_{m,t}>k).
\]
By definition of the total variation distance the previous inequality implies that 
    \[d_m(t)\geq \pi_m(S_m>t)-\Prob(B_{m,t}>t)=\pi_m(S_m>t).\]
    If we now set $t_m=\left\lfloor(1/2-\delta)(m-1)\right\rfloor$ for $\delta>0$, then it follows from Corollary \ref{cor:tail-estimate} that $d_m(t_m)\geq \pi_m(S_m>t_m)\to 1$ as $m \to \infty$.
    Thus, for any $\varepsilon\in(0,1)$ and sufficiently large $m$ it holds that $t_{\text{mix}}^{(m)}(\varepsilon)\geq t_m$, and the claim follows since $\delta>0$ is arbitrary.
\end{proof}

\begin{proof}[Proof of Theorem~\ref{thm:main2}]
The lower bound is given by Proposition \ref{prop:lower-bnd-mixing} and the upper bound is given by Proposition \ref{prop:upper-bound-mixing}.
\end{proof}
\section{Concluding remarks}\label{sec:conclusion}

Our analysis of stochastic sandpiles on $\Z$ leads to several further open questions, some of which we address below.

\textbf{Asymptotic density.} Consider a random configuration $\eta \in \Sigma_m$ with $\eta\sim \pi_m$, where $\pi_m$ being the stationary distribution of the driven dissipative sandpile chain on $\Sigma_m$. The stationary density is defined as
$$\frac{1}{m-1}\mathbb{E}_{\pi_m}\Big[\sum_{x\in I_m}\eta(x)\Big]=\rho_m.$$
Naturally, one would assume that as we increase the size of the interval, the influence of the boundary on vertices deep inside the interval decreases. Thus, a natural conjecture is, that the stationary density converges as we send $m$ to infinity.
\begin{conjecture}
    The limit $\rho_s:=\lim_{m\to \infty}\rho_m$ exists.
\end{conjecture}
A stronger assertion than convergence of the stationary density is that not only the boundary influence on the particle count becomes negligible as the interval size increases, but the behaviour of the stationary distributions themselves becomes asymptotically indifferent to the boundary influence. 

\begin{conjecture}
    There exists a distribution $\pi$ supported on stable sandpiles on $\Z$, such that $\pi_m\rightarrow\pi$ weakly, as $m\to\infty$.
\end{conjecture}

\textbf{Sharp mixing estimates and cutoff.} We have proven that the mixing time of the driven-dissipative stochastic sandpile grows linearly in the size of the interval, but our proofs do not give matching upper and lower bounds, and we believe that this should be the case.
\begin{conjecture}
    There exists $t_{\text{mix}}>0$ such that for all $\varepsilon>0$ it holds $\lim_{m\to\infty}\frac{t_{\text{mix}}^{(m)}(\varepsilon)}{m}=t_{\text{mix}}$.
    Furthermore, the limit $t_{\text{mix}}$ is related to the asymptotic average density via $t_{\text{mix}}=\rho_s$.
\end{conjecture}
Convergence of the mixing time independently of $\varepsilon>0$ already proves cutoff. It  would also be interesting to prove only cutoff, even without exact convergence of the mixing time.
\begin{conjecture}
    For all $0<\varepsilon<\frac12$ it holds $\lim_{m\to\infty}\frac{t_{\text{mix}}^{(m)}(\varepsilon)}{t_{\text{mix}}^{(m)}(1-\varepsilon)}=1$,
    that is, the driven-dissipative stochastic sandpile admits cutoff.
\end{conjecture}

Another potentially interesting question is to investigate the mixing time of the driven-dissipative stochastic sandpile on families of graphs other than intervals in $\Z$, such as complete graphs or trees. On complete graphs, the asymptotic density was shown to be equal to $1/2$ \cite{campailla2026stochasticsandpilemodelexact}.

\textbf{Density conjecture.} The density conjecture 
relates the behaviour of the driven-dissipative stochastic sandpile to the dynamics of the fixed-energy sandpile model, stating that the critical density $\rho_\text{fix}$ at which the fixed-energy model undergoes the phase transition agrees with the asymptotic density of the driven-dissipative model. 
\begin{conjecture}
For the stochastic sandpile model on $\Z$, the critical density $\rho_\text{fix}$ of the fixed-energy model and the asymptotic density $\rho_s$ of the driven-dissipative model coincide.
\end{conjecture}

\textbf{Single-source model.} Another way to analyze the dynamics of stochastic sandpiles is to start with all particles initially placed on a single vertex. When stabilizing this pile of particles, the set of visited vertices forms a random aggregate set, whose asymptotic geometry, as the number of initial particles increases, is assumed to converge to some natural limit set.
Furthermore, the density of occupied sites within the set of visited sites is believed to be related to the densities of the fixed-energy and driven-dissipative models introduced above.
\begin{conjecture}
Let \(A_n\) be the random set of vertices visited at least once during the evolution of the system started from a configuration with \(n\) particles at the origin of $\Z$ and all other sites empty. Then there exists a constant $\rho_{\text{single}}>0$ such that $n/|A_n|\to \rho_\text{single}$ in probability as $n\to \infty$. Moreover, $\rho_s=\rho_\text{single}=\rho_\text{fix}$. 
\end{conjecture}
This conjecture is commonly referred to as the \textit{ball conjecture}, since on $\Z^d$, for $d\geq 2$, it predicts that the aggregate converges to a Euclidean ball centered at the origin with volume $n/\rho_\text{fix}$. 
The density conjecture and the ball conjecture have both been proved for the activated random walk on $\mathbb Z$, first through a comparison with a percolation process in \cite{hoffman2024densityconjectureactivatedrandom} and then using a simpler argument based on a superadditivity property in \cite{forien2025newproofsuperadditivitydensity}.


\textbf{Use of artificial intelligence.} The authors developed the main ideas of this work and directed
its mathematical development. Throughout the project, the authors used large language models
as research assistants: to explore specific questions arising in the proofs, to check some arguments
and the cited results. The authors take responsibility for the mathematical content and presentation of the paper.

\textbf{Acknowledgments.}
This research was funded in part by the Austrian Science Fund (FWF) [10.55776/\allowbreak{}PAT3123425]. For open access purposes, the authors have applied a CC BY public copyright license to any author-accepted manuscript version arising from this submission.

\bibliography{literature}
\bibliographystyle{alpha}

\textsc{Concetta Campailla}, Universität Innsbruck, Institut für Mathematik, Technikerstraße 13,
A-6020 Innsbruck, Austria. \texttt{Maria.Campailla@uibk.ac.at}

\textsc{Robin Kaiser}, Department of Mathematics, CIT, Technische Universität München, Boltzmannstr. 3, D-85748 Garching bei München, Germany. \texttt{ro.kaiser@tum.de}

\textsc{Ecaterina Sava-Huss}, Universität Innsbruck, Institut für Mathematik, Technikerstraße 13,
A-6020 Innsbruck, Austria. \texttt{Ecaterina.Sava-Huss@uibk.ac.at}

\textsc{Julia Überbacher}, Universität Innsbruck, Institut für Mathematik, Technikerstraße 13,
A-6020 Innsbruck, Austria. \texttt{Julia.Ueberbacher@uibk.ac.at}

\end{document}